\documentclass[11pt]{article}

\usepackage[T1]{fontenc}
\usepackage[utf8]{inputenc}
\usepackage{lmodern}
\usepackage[margin=1in]{geometry}

\usepackage{amsmath,amssymb,amsthm,mathtools}
\usepackage{enumitem}
\usepackage[hidelinks]{hyperref}
\usepackage{microtype}
\usepackage{placeins}

\newtheorem{theorem}{Theorem}[section]
\newtheorem{proposition}[theorem]{Proposition}
\newtheorem{corollary}[theorem]{Corollary}
\newtheorem{lemma}[theorem]{Lemma}

\theoremstyle{definition}
\newtheorem{example}[theorem]{Example}

\theoremstyle{remark}
\newtheorem{remark}[theorem]{Remark}

\newcommand{\R}{\mathbb{R}}
\newcommand{\one}{\mathbf{1}}
\newcommand{\Lp}{\Lambda_+}
\newcommand{\Lm}{\Lambda_-}

\title{A variational characterization of algebraically positive matrices}
\author{Yavdat Il'yasov\\[2pt]
\small Institute of Mathematics of UFRC RAS,
112 Chernyshevsky Street, Ufa 450008, Russia\\
\small\texttt{ilyasov02@gmail.com}}
\date{}

\begin{document}
\maketitle

\begin{abstract}
A real matrix is algebraically positive if a real polynomial in the matrix
is entrywise strictly positive. Using the spectral characterization of
Kirkland, Qiao, and Zhan, we prove that this property is equivalent
to strict positivity of every right maximizer of the cone minimax quotient.
Excluding boundary maximizers on the right forces the maximizing ray to be
a right eigenvector ray, the corresponding left eigenvector to be strictly
positive, and the selected eigenvalue to be algebraically simple.
The common cone level gives a Collatz--Wielandt formula even when the
selected eigenvalue lies strictly between two other real eigenvalues.
At a level supplied by a positive trial vector, boundary exclusion can be
verified by linear inequalities on the faces of the orthant. Their dual
certificates give an explicit perturbation radius. A bisection procedure
finds such a certificate in finitely many steps for every algebraically
positive matrix in exact arithmetic.
\end{abstract}



\section{Introduction}

For a real matrix $A$, the quotient
\[
 R_A(u,v)=\frac{v^TAu}{v^Tu}
\]
defines a maximization problem on the nonnegative orthant by taking the
infimum over $v>0$ and then maximizing over $u\ge0$, $u\ne0$.
The cone minimax theorem of Il'yasov and Valeev~\cite{IlyasovValeev}
gives attainment for arbitrary real matrices. At the maximizing level
$\lambda$, the right maximizers satisfy $(A-\lambda I)u\ge0$.
Under what condition on these maximizers does the inequality become an
eigenvector equation and determine a simple eigenvalue?

Theorem~\ref{thm:characterization} answers this question. If every right
maximizer belongs to the interior of the orthant, the maximizers form a
single eigenvector ray. The same condition forces the left eigenvector
to be strictly positive and the eigenvalue to be algebraically simple.
Conversely, a simple real eigenvalue with positive right and left
eigenvectors excludes every boundary maximizer. By the spectral theorem
of Kirkland, Qiao, and Zhan~\cite{KirklandQiaoZhan}, precisely these
matrices are algebraically positive. Thus a condition on the right
extremizers alone characterizes the class. In~\cite{IlyasovValeev},
interior attainment on both sides was shown to make the common level an
eigenvalue with the attaining vectors as eigenvectors; here the condition
is imposed on the right only, and it also yields positivity on the left
and algebraic simplicity.

The distinction between one and every interior maximizer matters even in
dimension two. For the nilpotent Jordan block with upper off-diagonal
entry one, every nonzero nonnegative vector maximizes the quotient
(Example~\ref{ex:outside}). In the proof of our theorem, exclusion of
all boundary maximizers first forces the right kernel of $A-\lambda I$
to be one-dimensional. The same boundary condition then excludes every nonzero
nonnegative vector from the range. Since the range is a hyperplane,
its normal can be chosen strictly positive, giving the required left
eigenvector.

For irreducible nonnegative matrices the selected eigenvalue is the
Perron root~\cite{Perron,Frobenius,Collatz,Wielandt}. A scalar shift
gives the corresponding statement at the spectral bound for irreducible
matrices with nonnegative off-diagonal entries~\cite{BirkhoffVarga}.
Eventual positivity also imposes spectral dominance
\cite{Handelman,Noutsos2006}. Algebraic positivity permits a selected
eigenvalue in the interior of the real spectral interval.
Section~\ref{sec:inside}
exhibits such a matrix and certifies its middle eigenvalue using a trial
vector distinct from the eigenvector. Work on sign patterns
\cite{DasBandopadhyay,Das2022} studies which patterns admit
algebraically positive realizations. Here the matrix entries are given.

A positive trial vector supplies a lower level at which exclusion of the
coordinate faces can be certified by linear inequalities. The same trial
and dual vectors certify every matrix in an explicit norm neighborhood.
Section~\ref{sec:quantitative} derives this radius and gives a finite
certificate search on the algebraically positive class.
Section~\ref{sec:numerical-comparison} illustrates the bounds in the
original matrix coordinates. Section~\ref{sec:conclusion} discusses
the extension to infinite-dimensional problems.

\section{Cone minimax levels}
\label{sec:cone-levels}

Let $A\in\mathbb{R}^{n\times n}$, $n\ge2$, and set
\[
C=\mathbb{R}_+^n\setminus\{0\},
\qquad
C^\circ=\mathbb{R}_{>0}^n.
\]
All vector inequalities are understood componentwise, and
$\mathbf{1}$ denotes the vector whose entries are all equal
to one. For $v^Tu>0$, define
\[
R_A(u,v)=\frac{v^TAu}{v^Tu}.
\]
The denominator is positive on $C\times C^\circ$ and
$C^\circ\times C$.

We consider the variational levels
\begin{align}
	\Lp(A)
	&=\sup_{u\in C}\inf_{v\in C^\circ}R_A(u,v),
	\label{eq:upper}\\
	\Lm(A)
	&=\inf_{v\in C}\sup_{u\in C^\circ}R_A(u,v).
	\label{eq:lower}
\end{align}
Theorem~2.1 of~\cite{IlyasovValeev}, applied to the cone
$\mathbb{R}_+^n$, implies that both levels
are finite, that the outer extrema in
\eqref{eq:upper}--\eqref{eq:lower} are attained, and that
\begin{align}
	\Lp(A)
	&=\inf_{v\in C^\circ}\sup_{u\in C}R_A(u,v),
	\label{eq:mixed-upper}\\
	\Lm(A)
	&=\sup_{u\in C^\circ}\inf_{v\in C}R_A(u,v).
	\label{eq:mixed-lower}
\end{align}
A vector attaining the supremum in~\eqref{eq:upper} is called
a \emph{right quasi-eigenvector maximizer}; a vector attaining
the infimum in~\eqref{eq:lower} is called a
\emph{left quasi-eigenvector minimizer}.
We also use the shorter terms \emph{right maximizer} and
\emph{left minimizer}.

For strictly positive vectors, the inner extrema have the
coordinate representations
\begin{align}
	\inf_{v\in C^\circ}R_A(u,v)
	&=\min_i\frac{(Au)_i}{u_i},
	\qquad u>0,
	\label{eq:coordinate}\\
	\sup_{u\in C^\circ}R_A(u,v)
	&=\max_j\frac{(A^Tv)_j}{v_j},
	\qquad v>0.
	\label{eq:left-coordinate}
\end{align}
These identities follow by writing the quotient as a weighted
average of the corresponding coordinate ratios.

The right maximizers are precisely the vectors $u\in C$
satisfying
\begin{equation}
	(A-\Lp(A)I)u\ge0.
	\label{eq:right-residual}
\end{equation}
Indeed, if $u$ is a right maximizer, then
\[
v^T(A-\Lp(A)I)u\ge0
\qquad\text{for every }v>0,
\]
which implies~\eqref{eq:right-residual}.
Conversely, this residual inequality makes the inner infimum
at least $\Lp(A)$; by the definition of $\Lp(A)$, it must
equal $\Lp(A)$.

Similarly, the left minimizers are precisely the vectors
$v\in C$ satisfying
\begin{equation}
	(A-\Lm(A)I)^Tv\le0.
	\label{eq:left-residual}
\end{equation}
Thus a quasi-eigenvector need not be an eigenvector:
its residual may be nonzero and have one sign.
The next section characterizes when exclusion of boundary
extremizers forces both residuals to vanish.

\section{A characterization by exclusion of the boundary}
\label{sec:boundary-characterization}

A \emph{boundary vector} is a nonzero nonnegative vector
with at least one zero coordinate.

The right and left formulations are related by
\begin{equation}
	R_{-A^T}(v,u)=-R_A(u,v),
	\qquad
	\Lp(-A^T)=-\Lm(A).
	\label{eq:right-left-duality}
\end{equation}
In particular, the right maximizers of $-A^T$ are exactly
the left minimizers of $A$. We therefore state both versions
of the characterization.

\begin{theorem}[One-sided characterization of algebraic positivity]
	\label{thm:characterization}
	For $A\in\mathbb{R}^{n\times n}$, $n\ge2$, the following
	assertions are equivalent to algebraic positivity of $A$.
	\begin{enumerate}
		\item[\textup{(i)}]
		Every right quasi-eigenvector maximizer is strictly positive.

		\item[\textup{(ii)}]
		There exists $\alpha\le\Lp(A)$ such that each of the
		following $n$ systems is infeasible:
		\begin{equation}
			\begin{aligned}
				(A-\alpha I)u&\ge0,\\
				u&\ge0,\\
				u_i&=0,\\
				\mathbf{1}^Tu&=1,
			\end{aligned}
			\qquad i=1,\ldots,n.
			\label{eq:face-test}
		\end{equation}

		\item[\textup{(iii)}]
		There exists an algebraically simple real eigenvalue
		$\lambda$ with strictly positive right and left eigenvectors:
		\begin{equation}
			Ar=\lambda r,
			\qquad
			A^T\ell=\lambda\ell,
			\qquad r,\ell>0.
			\label{eq:positive-pair}
		\end{equation}

		\item[\textup{(iv)}]
		Every left quasi-eigenvector minimizer is strictly positive.

		\item[\textup{(v)}]
		There exists $\beta\ge\Lm(A)$ such that each of the
		following $n$ systems is infeasible:
		\begin{equation}
			\begin{aligned}
				(A-\beta I)^Tv&\le0,\\
				v&\ge0,\\
				v_i&=0,\\
				\mathbf{1}^Tv&=1,
			\end{aligned}
			\qquad i=1,\ldots,n.
			\label{eq:left-face-test}
		\end{equation}
	\end{enumerate}
	Whenever these assertions hold,
	\begin{equation}
		\Lp(A)=\Lm(A)=\lambda.
		\label{eq:equal-levels}
	\end{equation}
	Every right maximizer is a positive multiple of $r$, and
	every left minimizer is a positive multiple of $\ell$.
\end{theorem}

\begin{proof}
	By the spectral characterization of Kirkland, Qiao, and Zhan~\cite{KirklandQiaoZhan}, assertion \textup{(iii)} is equivalent to algebraic positivity. We first prove the equivalence of
	\textup{(i)}--\textup{(iii)}.

	\medskip
	\noindent
	\textup{(ii)}$\Rightarrow$\textup{(i)}.
	Let $\alpha\le\Lp(A)$ satisfy \textup{(ii)}.
	Every right maximizer $u$ satisfies
	\[
	(A-\alpha I)u
	=
	(A-\Lp(A)I)u+(\Lp(A)-\alpha)u
	\ge0.
	\]
	If $u_i=0$, then $u/(\mathbf{1}^Tu)$ solves the $i$th
	system in~\eqref{eq:face-test}, a contradiction.
	Hence every right maximizer is strictly positive.

	\medskip
	\noindent
	\textup{(i)}$\Rightarrow$\textup{(iii)}.
	Choose a right maximizer $u>0$ and write
	\[
	\lambda=\Lp(A),
	\qquad
	B=A-\lambda I.
	\]
	Then $Bu\ge0$. We claim that $B$ is singular. Otherwise choose
	$z=B^{-1}\one$. For all sufficiently small $t>0$, the vector
	$x=u+tz$ is strictly positive and $Bx=Bu+t\one>0$. Hence
	$\min_i(Ax)_i/x_i>\lambda$, contradicting
	\eqref{eq:coordinate} and the definition of $\Lp(A)$.

	Suppose that some nonzero $h\in\ker B$ is not proportional
	to $u$. Starting from $u$, move along the line $u+th$ in
	a direction that decreases at least one coordinate
	(if $h$ has a negative coordinate take $t>0$; otherwise
	$h\ge0$, $h\ne0$, and take $t<0$) until
	a coordinate first becomes zero. The resulting vector $w$
	is nonnegative and nonzero: simultaneous vanishing of all
	coordinates would imply that $h$ is proportional to $u$.
	Moreover,
	\[
	Bw=Bu\ge0.
	\]
	By~\eqref{eq:right-residual}, $w$ is a boundary right
	maximizer, contrary to \textup{(i)}.
	Thus every nonzero vector in $\ker B$ is proportional to $u$.
	Since $B$ is singular, this proves
	\begin{equation}
		\ker B=\operatorname{span}\{u\},
		\qquad
		Bu=0,
		\qquad
		\operatorname{rank}B=n-1.
		\label{eq:kernel}
	\end{equation}

	We next show that the range of $B$ contains no nonzero
	nonnegative vector. Suppose $Bz=q\ge0$ with $q\ne0$. Set
	\[
	c=\min_i z_i/u_i,\qquad w=z-cu.
	\]
	Then $w\ge0$ has a zero coordinate and $Bw=q\ne0$.
	Thus $w$ is a boundary maximizer by~\eqref{eq:right-residual},
	contrary to \textup{(i)}.

	By~\eqref{eq:kernel}, the range of $B$ is the hyperplane
	$v^\perp$ for a nonzero $v\in\ker B^T$. No coordinate of $v$
	can vanish, since otherwise this hyperplane contains a coordinate
	vector. Nor can two coordinates $v_i,v_j$ have opposite signs:
	then $|v_j|e_i+|v_i|e_j$ would be a nonzero nonnegative vector
	in $v^\perp$. Changing the sign of $v$ if necessary gives $v>0$.

	Finally, $\lambda$ is algebraically simple.
	Otherwise, the one-dimensional kernel in~\eqref{eq:kernel}
	would imply the existence of a generalized eigenvector
	$z$ satisfying $Bz=u$. Multiplication by $v^T$ would give
	\[
	0=v^TBz=v^Tu>0,
	\]
	a contradiction. Assertion \textup{(iii)} follows with
	$r=u$ and $\ell=v$.

	\medskip
	\noindent
	\textup{(iii)}$\Rightarrow$\textup{(ii)}.
	The positive eigenpair gives
	\[
	R_A(u,\ell)=\lambda
	\qquad(u\in C),
	\qquad
	R_A(r,v)=\lambda
	\qquad(v\in C).
	\]
	Using these identities in the definitions of the two levels
	yields~\eqref{eq:equal-levels}.
	We may therefore choose $\alpha=\lambda=\Lp(A)$.

	If $u\in C$ satisfies $(A-\lambda I)u\ge0$, then
	\[
	\ell^T(A-\lambda I)u=0.
	\]
	Since $\ell>0$, the residual vanishes.
	Simplicity implies $u=cr$ for some $c>0$, so $u$ has no
	zero coordinate. Hence all systems
	in~\eqref{eq:face-test} are infeasible.

	\medskip
	To obtain the left formulation, apply the equivalence
	just proved to $-A^T$.
	By~\eqref{eq:right-left-duality}, assertion \textup{(i)}
	for $-A^T$ is assertion \textup{(iv)} for $A$.
	Writing its trial level as $-\beta$, assertion \textup{(ii)}
	becomes \textup{(v)}, since
	\[
	-\beta\le\Lp(-A^T)
	\quad\Longleftrightarrow\quad
	\beta\ge\Lm(A)
	\]
	and
	\[
	(-A^T+\beta I)v\ge0
	\quad\Longleftrightarrow\quad
	(A-\beta I)^Tv\le0.
	\]
	Assertion \textup{(iii)} is preserved under this
	transformation, with the eigenvalue negated and the right
	and left eigenvectors interchanged.
	This proves all five equivalences.

	For uniqueness, pair~\eqref{eq:right-residual} with $\ell>0$
	and~\eqref{eq:left-residual} with $r>0$.
	At the common level $\lambda$, both residuals must vanish.
	Every right maximizer and left minimizer is therefore an
	eigenvector at $\lambda$, and algebraic simplicity gives
	uniqueness up to positive scaling.
\end{proof}

The universal quantifiers in \textup{(i)} and \textup{(iv)}
are essential. One interior extremizer does not exclude
boundary extremizers of the same type; see
Example~\ref{ex:outside} below.

\begin{lemma}[Monotonicity of boundary exclusion]
	\label{lem:mono}
	If the $i$th system in~\eqref{eq:face-test} is infeasible
	at $\alpha$, it is infeasible at every $\alpha'\ge\alpha$.
	If the $i$th system in~\eqref{eq:left-face-test} is
	infeasible at $\beta$, it is infeasible at every
	$\beta'\le\beta$.

	Consequently, assertion \textup{(ii)} of
	Theorem~\ref{thm:characterization} is equivalent to
	infeasibility of all right boundary systems at $\alpha=\Lp(A)$.
	Assertion \textup{(v)} is equivalent to infeasibility of all
	left boundary systems at $\beta=\Lm(A)$.
\end{lemma}

\begin{proof}
	A vector feasible for the right system at $\alpha'\ge\alpha$
	is feasible at $\alpha$, because
	\[
	(A-\alpha I)u
	=
	(A-\alpha'I)u+(\alpha'-\alpha)u
	\ge0.
	\]
	Likewise, a vector feasible for the left system at
	$\beta'\le\beta$ is feasible at $\beta$, because
	\[
	(A-\beta I)^Tv
	=
	(A-\beta'I)^Tv-(\beta-\beta')v
	\le0.
	\]
	These inclusions prove the monotonicity assertions.
	They also show that any admissible successful level can
	be replaced by the corresponding variational endpoint.
	Conversely, each endpoint is itself admissible.
\end{proof}

Thus increasing an admissible lower level
$\alpha\le\Lp(A)$ strengthens right boundary exclusion,
while decreasing an admissible upper level
$\beta\ge\Lm(A)$ strengthens left boundary exclusion.

\begin{corollary}[Collatz--Wielandt-type formula]
	\label{cor:collatz-wielandt}
	Let $A\in\mathbb{R}^{n\times n}$, $n\ge2$, be algebraically
	positive, and let $\lambda$, $r$, $\ell$ be as
	in~\eqref{eq:positive-pair}. Then
	\begin{equation}
		\lambda
		=\max_{u>0}\,\min_{1\le i\le n}\frac{(Au)_i}{u_i}
		=\min_{v>0}\,\max_{1\le j\le n}\frac{(A^Tv)_j}{v_j}.
		\label{eq:collatz-wielandt}
	\end{equation}
	The maximum is attained exactly on $\{cr:c>0\}$, and the
	minimum exactly on $\{c\ell:c>0\}$.
\end{corollary}

\begin{proof}
	By~\eqref{eq:coordinate}, the supremum over $u>0$ in the
	first expression does not exceed $\Lp(A)$, and
	$\min_i(Ar)_i/r_i=\lambda=\Lp(A)$ by~\eqref{eq:equal-levels}.
	If $u>0$ attains the maximum, then
	$\inf_{v\in C^\circ}R_A(u,v)=\Lp(A)$, so $u$ is a right
	maximizer and hence a positive multiple of $r$ by
	Theorem~\ref{thm:characterization}.
	Similarly, by~\eqref{eq:left-coordinate}, the infimum over
	$v>0$ in the second expression is at least $\Lm(A)=\lambda$,
	and it equals $\lambda$ at $v=\ell$. If $v>0$ attains the
	minimum, then $v$ is a left minimizer and hence a positive
	multiple of $\ell$.

	Alternatively, for $u>0$ the infimum over $v\in C$
	in~\eqref{eq:mixed-lower} also equals $\min_i(Au)_i/u_i$,
	and for $v>0$ the supremum over $u\in C$
	in~\eqref{eq:mixed-upper} equals $\max_j(A^Tv)_j/v_j$.
	Hence~\eqref{eq:mixed-lower} and~\eqref{eq:mixed-upper}
	identify the two expressions in~\eqref{eq:collatz-wielandt}
	with $\Lm(A)$ and $\Lp(A)$, respectively, for every real
	matrix; under algebraic positivity both equal $\lambda$
	by~\eqref{eq:equal-levels}.
\end{proof}

For an irreducible matrix with nonnegative off-diagonal entries, \eqref{eq:collatz-wielandt}
reduces after a scalar shift to the classical Collatz--Wielandt
formula~\cite{Collatz,Wielandt}, and $\lambda=s(A):=\max_{z\in\sigma(A)}\operatorname{Re}z$. In general,
$\lambda$ need not be extremal in the spectrum: for the matrix
in Section~\ref{sec:inside}, \eqref{eq:collatz-wielandt} gives $\lambda=0$,
whereas $\sigma(A)=\{-\sqrt3,0,\sqrt3\}$.

\begin{corollary}[Consistency with the classical case]
	\label{cor:classical}
	If $A$ is irreducible and its off-diagonal entries are either
	all nonnegative or all nonpositive, then every right maximizer
	and every left minimizer is strictly positive.
\end{corollary}

\begin{proof}
	Suppose first that the off-diagonal entries are nonnegative.
	For sufficiently large $\gamma$, the matrix $A+\gamma I$
	is irreducible and nonnegative. The Perron--Frobenius theorem
	gives an algebraically simple eigenvalue with positive right
	and left eigenvectors. Subtracting $\gamma I$ preserves
	these eigenvectors and simplicity, so assertion
	\textup{(iii)} of Theorem~\ref{thm:characterization} holds.

	If the off-diagonal entries are nonpositive, apply this to
	$-A$. Assertion \textup{(iii)} is preserved under
	$A\mapsto-A$, with the eigenvalue negated and the same
	eigenvectors.
\end{proof}

More generally, assertion \textup{(iii)}, and hence algebraic
positivity, is invariant under $A\mapsto aA+bI$ with $a\ne0$,
under transposition, and under similarity by a permutation
matrix or by a positive diagonal matrix.

\begin{example}[Matrices outside the class]
	\label{ex:outside}
	\textup{(a)} Let
	\[
	A=\begin{pmatrix}0&1\\0&0\end{pmatrix}.
	\]
	For $u\in C$ with $u_2>0$,
	\[
	R_A(u,v)=\frac{v_1u_2}{v_1u_1+v_2u_2}\ge0,
	\]
	and this quotient tends to zero as $v_1/v_2\to0$.
	If $u_2=0$, then $Au=0$.
	Hence
	\[
	\inf_{v>0}R_A(u,v)=0
	\qquad(u\in C),
	\]
	so $\Lp(A)=0$ and every vector in $C$ is a right maximizer.
	Interior and boundary maximizers therefore coexist.
	For every admissible $\alpha\le0$, the $i=2$ system
	in~\eqref{eq:face-test} is feasible with $u=e_1$.

	\medskip
	\noindent
	\textup{(b)} Let
	\[
	A=\begin{pmatrix}1&-1\\1&1\end{pmatrix},
	\qquad
	\sigma(A)=\{1+i,1-i\}.
	\]
	Since
	\[
	R_A(e_1,v)=1+\frac{v_2}{v_1},
	\]
	its infimum over $v>0$ is one, and $\Lp(A)\ge1$.
	For $u\in C$ with $u_1>0$,
	\[
	\inf_{v>0}R_A(u,v)
	\le
	\lim_{\varepsilon\downarrow0}
	R_A\bigl(u,(1,\varepsilon)^T\bigr)
	=
	1-\frac{u_2}{u_1}
	\le1.
	\]
	If $u_1=0$, then $u_2>0$ and
	\[
	R_A\bigl(u,(t,1)^T\bigr)=1-t\longrightarrow-\infty
	\qquad(t\to\infty).
	\]
	Thus $\Lp(A)=1$.
	The residual characterization gives
	\[
	(A-I)u=(-u_2,u_1)^T\ge0
	\quad\Longleftrightarrow\quad
	u=ce_1,\quad c>0.
	\]
	The right variational level is therefore attained only on
	the boundary, although the matrix has no real eigenvalue.

	Applying $A\mapsto -A^T$ gives the corresponding examples
	for left minimizers.
\end{example}

\subsection{Verification using positive trial vectors}

Positive trial vectors provide admissible levels without
prior knowledge of the variational extrema.
For $p,q>0$, set
\begin{equation}
	\alpha_p=\alpha_p(A)=\min_j\frac{(Ap)_j}{p_j},
	\qquad
	\beta_q=\beta_q(A)=\max_j\frac{(A^Tq)_j}{q_j}.
	\label{eq:alpha}
\end{equation}
The argument $A$ is omitted when the matrix is fixed.
By~\eqref{eq:coordinate}--\eqref{eq:left-coordinate},
\[
\alpha_p\le\Lp(A),
\qquad
\beta_q\ge\Lm(A).
\]
Thus one may choose a positive trial vector, compute its
level, and test the corresponding boundary systems.
The next result shows that this procedure is a
characterization of algebraic positivity and that successful
trial vectors form open sets.

\begin{corollary}
	\label{cor:trial-characterization}
	Define
	\[
	\mathcal{P}_A=
	\left\{
	p>0:
	\text{all systems in~\eqref{eq:face-test}
		are infeasible at }\alpha=\alpha_p
	\right\}
	\]
	and
	\[
	\mathcal{Q}_A=
	\left\{
	q>0:
	\text{all systems in~\eqref{eq:left-face-test}
		are infeasible at }\beta=\beta_q
	\right\}.
	\]
	Then
	\[
	\mathcal{P}_A\ne\varnothing
	\quad\Longleftrightarrow\quad
	\mathcal{Q}_A\ne\varnothing
	\quad\Longleftrightarrow\quad
	A\text{ is algebraically positive}.
	\]

	Both sets are open in $C^\circ$ and invariant under positive
	scaling. If $A$ is algebraically positive, then
	$\mathcal{P}_A$ contains every positive right eigenvector
	at $\lambda=\Lp(A)=\Lm(A)$, together with a neighborhood
	of each such vector. The analogous statement holds for
	$\mathcal{Q}_A$ and the positive left eigenvectors.
\end{corollary}

\begin{proof}
	If $p\in\mathcal{P}_A$, then $\alpha_p\le\Lp(A)$ supplies
	a level satisfying assertion \textup{(ii)} of
	Theorem~\ref{thm:characterization}. Hence $A$ is
	algebraically positive.

	Conversely, suppose that $A$ is algebraically positive.
	Let $r>0$ be its right eigenvector at the selected
	eigenvalue $\lambda$. Then $\alpha_r=\lambda=\Lp(A)$,
	and the proof of Theorem~\ref{thm:characterization} shows
	that all right boundary systems are infeasible at this
	level. Thus $r\in\mathcal{P}_A$.

	For openness, introduce the compact normalized boundary
	\[
	\Gamma=
	\left\{
	u\ge0:\mathbf{1}^Tu=1,\ \min_i u_i=0
	\right\}
	\]
	and the function
	\[
	G(p)=
	\max_{u\in\Gamma}
	\min_j\bigl((A-\alpha_p I)u\bigr)_j,
	\qquad p>0.
	\]
	All right boundary systems are infeasible at $\alpha_p$
	if and only if every $u\in\Gamma$ has at least one strictly
	negative residual coordinate. Compactness therefore gives
	\[
	p\in\mathcal{P}_A
	\quad\Longleftrightarrow\quad
	G(p)<0.
	\]

	For $p,\widehat p>0$ and $u\in\Gamma$, the corresponding
	residual coordinates differ by at most
	$|\alpha_p-\alpha_{\widehat p}|$, since $0\le u_j\le1$.
	Taking minima and maxima yields
	\[
	|G(p)-G(\widehat p)|
	\le|\alpha_p-\alpha_{\widehat p}|.
	\]
	The map $p\mapsto\alpha_p$ is continuous on $C^\circ$,
	so $G$ is continuous and $\mathcal{P}_A$ is open.
	Since $\alpha_{cp}=\alpha_p$ for $c>0$, this set is also
	invariant under positive scaling.

	Finally,
	\[
	\alpha_q(-A^T)=-\beta_q(A),
	\qquad
	\mathcal{Q}_A=\mathcal{P}_{-A^T}.
	\]
	The left-hand assertions follow by applying the right-hand
	result to $-A^T$ and using
	\eqref{eq:right-left-duality}.
\end{proof}

For a prescribed positive trial vector, verification requires
computing its level and solving $n$ linear feasibility
problems. A successful test on either side establishes all
conclusions of Theorem~\ref{thm:characterization}.

Failure for one trial vector is inconclusive.
For an algebraically positive matrix, the corollary guarantees
success of the right test for all sufficiently accurate positive
approximations to $r$, and of the left test for all sufficiently
accurate positive approximations to $\ell$.
A constructive search for a successful level is given in
Section~\ref{sec:quantitative}.

\section{Explicit certificates and verification}
\label{sec:certificates}

Let
\[
J_i=\{1,\ldots,n\}\setminus\{i\},
\qquad
H_i=(A-\alpha I)_{:,J_i}.
\]
Thus $H_i$ is obtained by deleting the $i$th column of
$A-\alpha I$. Deleting the coordinate $u_i=0$
transforms~\eqref{eq:face-test} into
\begin{equation}
	H_i z\ge0,
	\qquad
	z\ge0,
	\qquad
	\one^Tz=1.
	\label{eq:normalized-system}
\end{equation}

The next proposition is Ville's theorem of the alternative
\cite{Ville}, applied to $H_i^T$ and stated in the form needed for
the face tests; see also \cite{Schrijver}. We include its separation
proof to make the certificate construction self-contained.

\begin{proposition}
	\label{prop:certificate}
	System~\eqref{eq:normalized-system} is infeasible if and only if
	there exists $y^{(i)}\ge0$ such that
	\begin{equation}
		H_i^Ty^{(i)}<0.
		\label{eq:dual-certificate}
	\end{equation}
\end{proposition}

\begin{proof}
	If both a feasible $z$ and a vector satisfying
	\eqref{eq:dual-certificate} existed, then
	\[
	0\le (y^{(i)})^TH_i z<0,
	\]
	a contradiction.

	Conversely, infeasibility means that the compact convex set
	\[
	K_i=
	\{H_i z:z\ge0,\ \one^Tz=1\}
	\]
	is disjoint from the closed nonnegative cone $\R_+^n$.
	Strict separation gives a vector $y$ such that
	\[
	\sup_{x\in K_i}y^Tx
	<
	\inf_{q\in\R_+^n}y^Tq.
	\]
	The infimum on the right can be finite only if $y\ge0$,
	in which case it equals zero. Therefore
	\[
	y^TH_i e_j<0
	\]
	for every column of $H_i$. Taking $y^{(i)}=y$ proves
	\eqref{eq:dual-certificate}.
\end{proof}

Thus, with $\alpha=\alpha_p$, a certificate consists of one positive
trial vector $p$ and $n$ nonnegative vectors $y^{(i)}$ satisfying
\begin{equation}
	\bigl((A-\alpha I)^Ty^{(i)}\bigr)_j<0
	\qquad(j\ne i).
	\label{eq:full-certificate}
\end{equation}
These inequalities can be verified directly by matrix--vector
multiplication.

Their strictness also makes the certificate stable under sufficiently
small perturbations of the matrix. Indeed, for a fixed $p>0$, the map
\[
A\longmapsto
\alpha_p(A)=\min_j\frac{(Ap)_j}{p_j}
\]
is continuous. Each coordinate in~\eqref{eq:full-certificate}
therefore depends continuously on $A$.

The following consequence also follows directly from the polynomial
definition: if $f(A)>0$, the same polynomial remains positive on
matrices sufficiently close to $A$. The certificate proof records
that a fixed trial vector and fixed dual vectors can also be retained.
An explicit radius is given in
Proposition~\ref{prop:certificate-radius}.

\begin{corollary}
	The set of real matrices having an algebraically simple real
	eigenvalue with strictly positive right and left eigenvectors
	is open in $\R^{n\times n}$.
\end{corollary}

\begin{proof}
	For any matrix in this set, Theorem~\ref{thm:characterization}
	and Proposition~\ref{prop:certificate} provide a positive trial
	vector and strict certificates~\eqref{eq:full-certificate}.
	The same vectors remain certificates for all sufficiently small
	perturbations, with $\alpha$ recomputed from the fixed trial vector.
	Theorem~\ref{thm:characterization} then applies to each perturbed
	matrix.
\end{proof}

\begin{remark}[Comparison with the polynomial test]
	\label{rem:polynomial}
	By Cayley--Hamilton, algebraic positivity can be tested using
	polynomials of degree at most $n-1$; see~\cite{KirklandQiaoZhan}.
	Consequently, it is equivalent to feasibility of the linear system
	\[
	\sum_{k=0}^{n-1}c_k A^k\ge\one\one^T,
	\qquad c_0,\ldots,c_{n-1}\in\R,
	\]
	where the inequality is entrywise. Indeed, any strictly positive
	polynomial in $A$ can be scaled to satisfy this bound, and the
	converse is immediate.

	The polynomial test and the face tests therefore give two ways to
	verify the same matrix property. The former searches for polynomial
	coefficients; the latter uses a positive trial vector to select a
	level and checks the faces of the cone at that level. The face tests
	avoid forming powers of $A$ and connect the certificates directly to
	the variational level and its maximizers. Their computational
	performance relative to the polynomial test is a separate question.
\end{remark}

\section{An eigenvalue inside the spectrum}
\label{sec:inside}

Consider
\begin{equation}
A=
\begin{pmatrix}
-1&1&0\\
1&0&-1\\
0&-1&1
\end{pmatrix}.
\label{eq:example}
\end{equation}
This matrix is symmetric and irreducible, but its off-diagonal
entries have both signs. It is therefore not essentially positive;
here a matrix is called essentially positive if it is irreducible
and its off-diagonal entries are nonnegative.

Choose
\[
p=(1,1,11/10)^T.
\]
Then
\[
Ap=(0,-1/10,1/10)^T,
\qquad
\alpha=\min\{0,-1/10,1/11\}=-\frac1{10}.
\]
The vectors
\[
y^{(1)}=(0,2,1)^T,
\qquad
y^{(2)}=(2,1,0)^T,
\qquad
y^{(3)}=(1,0,2)^T
\]
give
\begin{align*}
(A-\alpha I)^Ty^{(1)}
&=(2,-4/5,-9/10)^T,\\
(A-\alpha I)^Ty^{(2)}
&=(-4/5,21/10,-1)^T,\\
(A-\alpha I)^Ty^{(3)}
&=(-9/10,-1,11/5)^T.
\end{align*}
For each $i$, all coordinates other than the $i$th are strictly
negative. Theorem~\ref{thm:characterization} therefore applies.

Since $A\one=0$,
\[
\Lp(A)=\Lm(A)=0,
\]
and both quasi-eigenvector directions are generated by $\one$.
However,
\[
\det(tI-A)=t(t^2-3),
\qquad
\sigma(A)=\{-\sqrt3,0,\sqrt3\}.
\]
The variationally selected eigenvalue is the middle eigenvalue.
It is neither the spectral radius nor the spectral bound, and,
by Corollary~\ref{cor:collatz-wielandt},
$\max_{u>0}\min_i(Au)_i/u_i=0$ although $\rho(A)=\sqrt3$.

This example illustrates how the face certificates detect algebraic
positivity from a trial vector that is not an eigenvector.
The selected eigenvalue is not the spectral bound, as it would be
for an essentially positive matrix. This is consistent with the
spectral characterization of algebraic positivity, which imposes
no dominance condition.

\begin{remark}
	The eigenvalue selected by
	Theorem~\ref{thm:characterization} need not be dominant.
	If, in addition,
	\[
	\lambda>0,
	\qquad
	|\mu|<\lambda
	\quad
	\text{for every }\mu\in\sigma(A)\setminus\{\lambda\},
	\]
	then both $A$ and $A^T$ possess the strong
	Perron--Frobenius property. By Noutsos
	\cite[Theorem~2.2]{Noutsos2006}, $A$ is eventually positive.
	Conversely, eventual positivity implies these spectral
	properties and hence the equivalent conditions of
	Theorem~\ref{thm:characterization}.

	Thus the boundary-exclusion characterization applies to the
	known class of algebraically positive matrices, while eventual
	positivity imposes the additional positivity and strict spectral
	dominance conditions above.
\end{remark}

\section{Quantitative certificates and a constructive search}
\label{sec:quantitative}

The boundary-exclusion criterion provides both a qualitative
characterization and a means of verification. In this section,
we derive an explicit perturbation bound, formulate linear
programs for computing certificates, and give a search procedure
that finds a certificate for every algebraically positive matrix.
All statements concerning feasibility and finite termination
are understood in exact arithmetic.

\subsection{An explicit radius of stability}

Let $p>0$ and recall
\[
\alpha_p(A)=\min_{1\le j\le n}\frac{(Ap)_j}{p_j}.
\]
Suppose that nonnegative vectors $y^{(i)}$, $i=1,\ldots,n$,
satisfy
\[
\bigl((A-\alpha_p(A)I)^Ty^{(i)}\bigr)_j<0
\qquad(j\ne i).
\]
Write
\[
\eta_{ij}
=
-\bigl((A-\alpha_p(A)I)^Ty^{(i)}\bigr)_j>0,
\qquad j\ne i,
\]
and set
\[
\kappa(p)=
\frac{\max_j p_j}{\min_j p_j}.
\]
Throughout this section, $\|\cdot\|_\infty$ denotes the
induced matrix infinity norm:
\[
\|E\|_\infty=\max_i\sum_j|e_{ij}|.
\]

\begin{proposition}
	\label{prop:certificate-radius}
	Under the preceding assumptions, define
	\begin{equation}
		\varepsilon_{\mathrm{cert}}
		=
		\min_{\substack{1\le i\le n\\j\ne i}}
		\frac{\eta_{ij}}
		{\|y^{(i)}\|_1+\kappa(p)y^{(i)}_j}.
		\label{eq:certificate-radius}
	\end{equation}
	Then $\varepsilon_{\mathrm{cert}}>0$.

	For every real perturbation $E$ satisfying
	\[
	\|E\|_\infty<\varepsilon_{\mathrm{cert}},
	\]
	the same vectors $p$ and $y^{(i)}$ certify boundary exclusion
	for $\widetilde A=A+E$, with the level recomputed as
	$\alpha_p(\widetilde A)$. Consequently, $\widetilde A$
	satisfies the equivalent conditions of
	Theorem~\ref{thm:characterization}.
\end{proposition}

\begin{proof}
	For every coordinate $j$,
	\[
	\left|\frac{(Ep)_j}{p_j}\right|
	\le
	\frac{\max_k p_k}{p_j}\sum_k|e_{jk}|
	\le
	\kappa(p)\|E\|_\infty.
	\]
	The elementary inequality
	\[
	|\min_j a_j-\min_j b_j|
	\le\max_j|a_j-b_j|
	\]
	therefore gives
	\begin{equation}
		|\alpha_p(A+E)-\alpha_p(A)|
		\le\kappa(p)\|E\|_\infty.
		\label{eq:trial-level-perturbation}
	\end{equation}

	Let
	\[
	d=\alpha_p(A+E)-\alpha_p(A).
	\]
	For $y=y^{(i)}\ge0$ and $j\ne i$, we have
	\[
	\begin{aligned}
		\bigl((A+E-\alpha_p(A+E)I)^Ty\bigr)_j
		&=
		-\eta_{ij}+(E^Ty)_j-dy_j\\
		&\le
		-\eta_{ij}
		+\|E\|_\infty\|y\|_1
		+|d|y_j\\
		&\le
		-\eta_{ij}
		+\|E\|_\infty
		\bigl(\|y\|_1+\kappa(p)y_j\bigr).
	\end{aligned}
	\]
	Here we used $|e_{kj}|\le\|E\|_\infty$.
	The final expression is strictly negative whenever
	$\|E\|_\infty<\varepsilon_{\mathrm{cert}}$.

	Each $y^{(i)}$ is nonzero, since it satisfies a strict
	certificate inequality. Thus all denominators
	in~\eqref{eq:certificate-radius} are positive.
	The conclusion follows from the dual certificate
	criterion and Theorem~\ref{thm:characterization}.
\end{proof}

The bound is unchanged if $p$ or any individual $y^{(i)}$
is multiplied by a positive scalar.
It is a certified lower bound for a radius of stability,
rather than an exact distance to the complement of the
class of algebraically positive matrices.

\subsection{Linear programs for certificate margins}
\label{subsec:margin-programs}

Fix a real level $\alpha$. With $J_i$ as in
Section~\ref{sec:certificates},
write $H_i(\alpha)=(A-\alpha I)_{:,J_i}$ to indicate the
dependence of $H_i$ on $\alpha$.

For each $i$, consider the linear program
\begin{equation}
	\begin{aligned}
		\tau_i(\alpha)=\max_{y,\tau}\quad &\tau,\\
		\text{subject to}\quad
		&H_i(\alpha)^Ty\le-\tau\one,\\
		&y\ge0,\qquad \one^Ty=1.
	\end{aligned}
	\label{eq:margin-lp}
\end{equation}
The variable $\tau$ is unrestricted in sign.
The vector $\one$ in each constraint has the appropriate
dimension.

\begin{proposition}
	\label{prop:margin-lp}
	The optimal value in~\eqref{eq:margin-lp} is finite and
	attained. Moreover,
	\[
	\tau_i(\alpha)>0
	\]
	if and only if the $i$th boundary system
	in~\eqref{eq:face-test} is infeasible.
\end{proposition}

\begin{proof}
	Let
	\[
	\Delta=\{y\in\mathbb{R}^n:y\ge0,\ \one^Ty=1\}.
	\]
	Eliminating $\tau$ gives
	\begin{equation}
		\tau_i(\alpha)
		=
		\max_{y\in\Delta}
		\min_{j\in J_i}
		\left\{-(A^Ty)_j+\alpha y_j\right\}.
		\label{eq:margin-representation}
	\end{equation}
	The objective is continuous on the compact set $\Delta$,
	so the maximum is finite and attained.

	A positive optimal value gives a vector $y\ge0$ with
	$H_i(\alpha)^Ty<0$, which excludes the corresponding
	boundary system.
	Conversely, any strict dual certificate is nonzero and
	can be normalized to belong to $\Delta$. Its finitely
	many strict inequalities then give a positive feasible
	value of $\tau$.
\end{proof}

Define
\[
\tau_{\min}(\alpha)=\min_{1\le i\le n}\tau_i(\alpha).
\]
At an admissible level $\alpha\le\Lp(A)$,
the condition $\tau_{\min}(\alpha)>0$ certifies all
assertions of Theorem~\ref{thm:characterization}.
The normalization $\one^Ty=1$ makes the margins
comparable across the different faces.

\begin{lemma}
	\label{lem:margin-properties}
	Each function $\tau_i$ is nondecreasing and
	$1$-Lipschitz on $\mathbb{R}$. More precisely, if
	$\alpha\le\beta$, then
	\begin{equation}
		0\le\tau_i(\beta)-\tau_i(\alpha)\le\beta-\alpha.
		\label{eq:margin-monotonicity}
	\end{equation}
	The same properties hold for $\tau_{\min}$.
\end{lemma}

\begin{proof}
	For $y\in\Delta$ and $j\in J_i$,
	\[
	-(A^Ty)_j+\beta y_j
	=
	-(A^Ty)_j+\alpha y_j+(\beta-\alpha)y_j.
	\]
	Since $0\le y_j\le1$, the increase lies between zero
	and $\beta-\alpha$. Taking the minimum over $j\in J_i$
	and then the maximum over $y\in\Delta$ proves
	\eqref{eq:margin-monotonicity}.
	Taking the minimum over $i$ gives the corresponding
	statement for $\tau_{\min}$.
\end{proof}

When $\alpha=\alpha_p(A)$ and all margins are positive,
optimal vectors from~\eqref{eq:margin-lp} can be inserted
directly into~\eqref{eq:certificate-radius}.
For these vectors,
\begin{equation}
	\varepsilon_{\mathrm{cert}}
	\ge
	\frac{\tau_{\min}(\alpha_p(A))}{1+\kappa(p)}.
	\label{eq:simplified-radius}
\end{equation}
Indeed,
\[
\eta_{ij}\ge\tau_i(\alpha_p(A)),
\qquad
\|y^{(i)}\|_1=1,
\qquad
0\le y^{(i)}_j\le1.
\]
Maximizing the uniform margin need not maximize
the radius in~\eqref{eq:certificate-radius}, but
it gives a direct linear-programming construction
of strict certificates.

\subsection{Searching for an admissible level}
\label{subsec:level-search}

A successful trial vector need not be supplied in advance.
For a fixed $\alpha\in\mathbb{R}$, consider the feasibility
problem
\begin{equation}
	\begin{aligned}
		(A-\alpha I)u&\ge0,\\
		u&\ge0,\\
		\one^Tu&=1.
	\end{aligned}
	\tag{$F_\alpha$}
	\label{eq:level-feasibility}
\end{equation}

\begin{lemma}
	\label{lem:level-feasibility}
	System~\eqref{eq:level-feasibility} is feasible if and
	only if
	\[
	\alpha\le\Lp(A).
	\]
\end{lemma}

\begin{proof}
	If $u$ is feasible, then
	\[
	R_A(u,v)\ge\alpha
	\qquad(v>0).
	\]
	Taking the inner infimum and then the outer supremum
	gives $\Lp(A)\ge\alpha$.

	Conversely, let $\alpha\le\Lp(A)$ and choose a
	normalized right maximizer $u$. Its residual satisfies
	\[
	(A-\alpha I)u
	=
	(A-\Lp(A)I)u
	+(\Lp(A)-\alpha)u
	\ge0.
	\]
	Thus $u$ is feasible.
\end{proof}

An initial bracket is available explicitly:
\begin{equation}
	L_0=\min_i(A\one)_i,
	\qquad
	U_0=\|A\|_\infty+1.
	\label{eq:initial-bracket}
\end{equation}
The vector $\one/n$ is feasible at $L_0$.
To see that $U_0$ is infeasible, suppose that $u$ were
feasible and choose $i$ with $u_i=\max_j u_j>0$.
Then
\[
U_0u_i\le(Au)_i
\le\sum_j|a_{ij}|u_j
\le\|A\|_\infty u_i,
\]
a contradiction. Hence
\[
L_0\le\Lp(A)<U_0.
\]

We use the following procedure.
\begin{enumerate}
	\item
	Set $L=L_0$, $U=U_0$, and store the feasible vector
	$u=\one/n$ at $L$.

	\item
	Solve the $n$ margin programs
	\eqref{eq:margin-lp} at $L$.
	If all optimal values are positive, return $L$,
	the stored vector $u$, and optimal dual vectors
	$y^{(i)}$. Otherwise, proceed to step~3.

	\item
	Set $\beta=(L+U)/2$ and test
	\eqref{eq:level-feasibility} at $\beta$.
	If it is infeasible, replace $U$ by $\beta$ and repeat
	step~3.
	If it is feasible, replace $L$ by $\beta$, store a
	feasible vector $u$, and return to step~2.
\end{enumerate}

Checking the initial lower level is essential:
it may already equal $\Lp(A)$.

\begin{theorem}
	\label{thm:finite-certificate-search}
	The procedure returns a certificate only for matrices
	satisfying Theorem~\ref{thm:characterization}.
	For every algebraically positive matrix, it returns a
	certificate after finitely many steps.

	At termination, the stored vector $p=u$ is strictly
	positive. The returned dual vectors are also strict
	certificates at the trial level $\alpha_p(A)$.
\end{theorem}

\begin{proof}
	At every stage, the maintained bracket satisfies
	\[
	L\le\lambda:=\Lp(A)<U,
	\]
	and the stored vector is feasible at $L$.
	If all margin programs have positive optimal values,
	every boundary system at $L$ is infeasible.
	Theorem~\ref{thm:characterization} therefore applies.

	Assume now that $A$ is algebraically positive.
	Then $\lambda$ is its simple real eigenvalue with
	strictly positive right and left eigenvectors.
	All boundary systems are infeasible at $\lambda$, so
	Proposition~\ref{prop:margin-lp} gives
	\[
	\delta:=\min_i\tau_i(\lambda)>0.
	\]
	By Lemma~\ref{lem:margin-properties},
	\[
	\tau_{\min}(L)\ge\delta-(\lambda-L).
	\]
	Consequently, all margins are positive whenever
	\[
	\lambda-\delta<L\le\lambda.
	\]

	Suppose that the procedure does not terminate.
	After $k$ bisection steps,
	\[
	U-L=2^{-k}(U_0-L_0).
	\]
	Since $L\le\lambda<U$, the lower bound eventually
	belongs to $(\lambda-\delta,\lambda]$.
	Every lower bound is tested when it is first introduced,
	including the initial one. A lower bound in this interval
	would therefore cause termination, a contradiction.

	At termination, a zero coordinate of the stored
	feasible vector would produce a feasible boundary
	system. Hence $p=u>0$.
	Its feasibility implies
	\[
	L\le\alpha_p(A)\le\lambda.
	\]
	For every returned certificate $y^{(i)}\ge0$ and $j\ne i$,
	\[
	\begin{aligned}
		\bigl((A-\alpha_p(A)I)^Ty^{(i)}\bigr)_j
		&=
		\bigl((A-LI)^Ty^{(i)}\bigr)_j\\
		&\quad-(\alpha_p(A)-L)y^{(i)}_j
		<0.
	\end{aligned}
	\]
	Thus the same dual vectors certify the trial level.
\end{proof}

\begin{proposition}[Number of steps and certificate bounds]
	\label{prop:step-bound}
	Let $A$ be algebraically positive, and set
	\[
	\lambda=\Lp(A),
	\qquad
	\delta=\min_i\tau_i(\lambda)>0.
	\]
	The procedure of Section~\ref{subsec:level-search}
	terminates after at most
	\begin{equation}
		k=
		\max\left\{
		0,
		\left\lceil
		\log_2\frac{U_0-L_0}{\delta}
		\right\rceil
		\right\}
		\label{eq:bisection-step-bound}
	\end{equation}
	bisection steps. It therefore solves at most $k$
	level-feasibility problems and $n(k+1)$ margin programs.

	Let $L$ be the level at termination, let $p$ be the
	returned positive vector, and let the returned dual
	vectors be optimal solutions of~\eqref{eq:margin-lp}
	at $L$. Then
	\begin{equation}
		\tau_{\min}(\alpha_p(A))
		\ge\tau_{\min}(L)>0,
		\qquad
		\tau_{\min}(L)\ge\delta-(\lambda-L).
		\label{eq:terminal-margin-bounds}
	\end{equation}
	For the radius computed from these returned vectors,
	\begin{equation}
		\varepsilon_{\mathrm{cert}}
		\ge
		\frac{\tau_{\min}(L)}{1+\kappa(p)}>0.
		\label{eq:terminal-radius-bound}
	\end{equation}
	In particular,
	\[
	\varepsilon_{\mathrm{cert}}
	\ge
	\frac{\delta-(\lambda-L)}{1+\kappa(p)}.
	\]
\end{proposition}

\begin{proof}
	Throughout the procedure, $L\le\lambda<U$.
	After $j$ bisection steps,
	\[
	U-L=2^{-j}(U_0-L_0).
	\]
	For $j=k$, the definition of $k$ gives $U-L\le\delta$.
	The strict upper bound $\lambda<U$ therefore yields
	\[
	\lambda-L<U-L\le\delta.
	\]
	By Lemma~\ref{lem:margin-properties},
	\[
	\tau_{\min}(L)\ge\delta-(\lambda-L)>0.
	\]
	Since the current lower level was tested when it was
	introduced, the procedure must have terminated by this
	stage. If $k=0$, the same argument shows that the initial
	test already succeeds.

	Each bisection step solves one level-feasibility problem.
	The margin programs are solved at the initial lower
	level and after each accepted new lower level.
	There are at most $k$ such updates, giving at most
	$n(k+1)$ margin programs.

	At termination, Theorem~\ref{thm:finite-certificate-search}
	gives $p>0$ and $\alpha_p(A)\ge L$.
	Monotonicity and the Lipschitz estimate from
	Lemma~\ref{lem:margin-properties} imply
	\eqref{eq:terminal-margin-bounds}.

	For the returned vectors and $j\ne i$,
	\[
	\begin{aligned}
		\eta_{ij}
		&=
		-\bigl((A-\alpha_p(A)I)^Ty^{(i)}\bigr)_j\\
		&=
		-\bigl((A-LI)^Ty^{(i)}\bigr)_j
		+(\alpha_p(A)-L)y^{(i)}_j\\
		&\ge\tau_i(L).
	\end{aligned}
	\]
	The vectors are normalized by $\|y^{(i)}\|_1=1$,
	so every denominator in~\eqref{eq:certificate-radius}
	is at most $1+\kappa(p)$.
	This proves~\eqref{eq:terminal-radius-bound} and the
	remaining inequality.
\end{proof}

The step bound depends on the margins at the unknown
level $\lambda$ and is therefore an a priori termination
estimate. The algorithm does not require $\lambda$ or
$\delta$: its stopping condition is the verified
positivity of the margins at the current admissible level.
The proposition counts linear problems, rather than
the arithmetic operations required to solve them.

The returned dual vectors are optimal at $L$, but need
not be optimal at $\alpha_p(A)$. Accordingly,
\eqref{eq:terminal-radius-bound} uses $\tau_{\min}(L)$.
Re-solving the margin programs at $\alpha_p(A)$ gives
the alternative bound~\eqref{eq:simplified-radius}
for the newly computed vectors.

The finite-termination assertion is one-sided.
For a matrix outside the characterized class, the
procedure cannot return a successful certificate,
but it need not terminate.
The polynomial feasibility test discussed earlier
provides a separate way to decide algebraic positivity
in exact arithmetic.

An implementation may stop testing a particular lower
level as soon as one nonpositive margin is found.
For floating-point computations, solver termination
must be distinguished from verification of a certificate.
The returned margins should be checked with bounds on
numerical error, or by exact arithmetic when the data
permit it. The perturbation bound applies to the
verified margins.

\begin{remark}[The left-hand construction]
	The corresponding left-hand construction is obtained
	by applying this section to $-A^T$.
	It uses the upper trial level
	\[
	\beta_q(A)=\max_j\frac{(A^Tq)_j}{q_j},
	\qquad q>0,
	\]
	because
	\[
	\alpha_q(-A^T)=-\beta_q(A).
	\]
	The transformed feasibility problem is
	\[
	(A-\beta I)^Tv\le0,
	\qquad v\ge0,
	\qquad \one^Tv=1,
	\]
	which is feasible precisely when $\beta\ge\Lm(A)$.
	Thus the left procedure searches for a successful
	admissible upper level.

	The perturbation estimate obtained by this transformation
	is expressed in the induced matrix $1$-norm, since
	\[
	\|-E^T\|_\infty=\|E\|_1.
	\]
	All statements concerning certificate margins and finite
	termination carry over under the same transformation.
\end{remark}

Section~\ref{sec:numerical-comparison} reports verified certificate
margins and perturbation radii.

\section{Numerical experiments}
\label{sec:numerical-comparison}

\subsection{Test matrices and implementation}

The positive structured cases are the matrix
$A_{\mathrm{sym}}$ in~\eqref{eq:example} and
\[
C_b=
\begin{pmatrix}
	1&1-b&1+b\\
	1+b&1&1-b\\
	1-b&1+b&1
\end{pmatrix},
\qquad b\in\{3/2,2,4\}.
\]
The eigenvalues of $C_b$ are $3$ and $\pm i\sqrt{3}b$, and its
positive right and left eigenvectors at $3$ are proportional
to $\mathbf{1}$; for $b=2,4$, the selected eigenvalue does not
dominate the spectrum in modulus. Six further positive cases
are diagonally similar to signed path Laplacians. Index the
vertices by $j=0,\ldots,n-1$ and the edges by
$j=0,\ldots,n-2$, let $N\in\mathbb{R}^{n\times(n-1)}$ have
columns $-e_j+e_{j+1}$, and set
\[
S=-N\operatorname{diag}(w)N^T,
\quad
w_j=(-1)^j\bigl(1+(j\bmod3)\bigr),
\]
\[
D_{jj}=2^{s(j\bmod4)},
\quad
P_{n,s}=D^{-1}SD,
\]
with $n\in\{6,10,16\}$ and $s\in\{1,4\}$. Since all edge
weights are nonzero and $N$ has full column rank,
$Sx=0\Leftrightarrow N^Tx=0\Leftrightarrow
x\in\operatorname{span}\{\mathbf{1}\}$, and the symmetry of
$S$ implies that zero is algebraically simple. Thus $P_{n,s}$
has an algebraically simple zero eigenvalue with positive
eigenvectors $r=D^{-1}\mathbf{1}$ and $\ell=D\mathbf{1}$,
and all ten matrices are algebraically positive. The three
negative controls are
\[
\begin{pmatrix}0&1\\0&0\end{pmatrix},
\qquad
\begin{pmatrix}1&-1\\1&1\end{pmatrix},
\qquad
I_3;
\]
the first and third have no algebraically simple eigenvalue,
while the second has no real eigenvalue.

The computations used Python~3.12.14, NumPy~2.3.5, and
SciPy~1.17.0 with the HiGHS linear programming solver, with
primal and dual feasibility tolerances $10^{-9}$ and OpenBLAS
restricted to one thread. The procedure of
Section~\ref{subsec:level-search} was applied to $M=A$
(unbalanced) and to $M=B=T^{-1}AT$ (balanced), where $T$ is the
positive diagonal matrix returned by SciPy's
\texttt{matrix\_balance} with permutations disabled; the
bracket~\eqref{eq:initial-bracket} was computed from $M$, and
the boundary systems were tested at $L_0$ before bisection.
Each boundary test solved all $n$ margin programs. A candidate
was accepted only if the numerical margin exceeded $10^{-8}$
and exact rational verification succeeded. The bisection limits
were forty for the positive cases and fifteen for the negative
controls. The polynomial comparison used degree at most $n-1$, a Chebyshev basis
for the scaled balanced matrix, and column scaling of the linear program.
Numerical trial and dual vectors were reconstructed as rational
vectors with denominators bounded by $10^9$. Balanced
certificates were transported by $p=T\widetilde p$ and
$y^{(i)}=T^{-1}\widetilde y^{(i)}$, which preserves the trial
level and the certificate signs:
\[
\alpha_p(A)=\alpha_{\widetilde p}(B),
\qquad
(A-\alpha_p I)^Ty^{(i)}
=
T^{-1}(B-\alpha_p I)^T\widetilde y^{(i)}.
\]
For both boundary implementations, $\alpha_p$ was recomputed
from the original matrix, and $p>0$, $y^{(i)}\ge0$ and
$\eta_{ij}=-\bigl((A-\alpha_p I)^Ty^{(i)}\bigr)_j>0$
$(j\ne i)$ were verified exactly. We report the normalized
margin $\eta=\min_{i,j\ne i}\eta_{ij}/\|y^{(i)}\|_1$ and the
radius~\eqref{eq:certificate-radius}; both are invariant under
positive rescaling of the individual certificate vectors, and
they are achieved values, not necessarily optimal margins at
the recomputed trial level. Every reported radius guarantees
algebraic positivity of $A+E$ for
$\|E\|_\infty<\varepsilon_{\mathrm{cert}}$ in the original
coordinates. Polynomial coefficients were likewise
reconstructed as rational numbers, and entrywise positivity of
the resulting matrix polynomial was checked exactly;
verification on the balanced matrix suffices because positive
diagonal similarity preserves entrywise positivity.
Intermediate bisection decisions used floating-point
arithmetic; final certificates were verified independently of
those decisions.

\subsection{Structured matrices}

Both boundary implementations and the balanced polynomial test certified
all ten positive cases. The balanced polynomial test was faster in all
ten: median elapsed times over five runs, including exact verification,
were $4.4$--$615$~ms for the polynomial test, against
$13$--$9087$~ms and $14$--$6483$~ms for the unbalanced and balanced
boundary methods.
Table~\ref{tab:balancing-certificates} gives the margins and radii
verified for the two boundary implementations.

\begin{table}[ht]
	\centering
	\small
	\begin{tabular}{lrrrr}
		\hline
		Case & $\eta_0$ & $\eta_b$
		& $\varepsilon_0$ & $\varepsilon_b$\\
		\hline
		$A_{\mathrm{sym}}$
		& $0.3333$ & $0.3333$ & $0.2000$ & $0.2000$\\
		$C_{3/2}$
		& $0.8750$ & $0.8750$ & $0.5000$ & $0.5000$\\
		$C_2$
		& $1.167$ & $1.167$ & $0.6364$ & $0.6364$\\
		$C_4$
		& $2.111$ & $2.111$ & $1.118$ & $1.118$\\
		$P_{6,1}$
		& $4.067\times10^{-3}$ & $2.258\times10^{-3}$
		& $9.397\times10^{-4}$ & $1.807\times10^{-3}$\\
		$P_{6,4}$
		& $2.111\times10^{-4}$ & $1.326\times10^{-5}$
		& $6.322\times10^{-7}$ & $1.294\times10^{-6}$\\
		$P_{10,1}$
		& $8.534\times10^{-3}$ & $1.112\times10^{-3}$
		& $1.442\times10^{-3}$ & $1.035\times10^{-3}$\\
		$P_{10,4}$
		& $6.685\times10^{-5}$ & $1.999\times10^{-6}$
		& $2.134\times10^{-8}$ & $1.832\times10^{-6}$\\
		$P_{16,1}$
		& $4.732\times10^{-4}$ & $8.052\times10^{-4}$
		& $3.045\times10^{-5}$ & $5.932\times10^{-4}$\\
		$P_{16,4}$
		& $9.400\times10^{-6}$ & $1.980\times10^{-6}$
		& $3.369\times10^{-9}$ & $5.293\times10^{-7}$\\
		\hline
	\end{tabular}
	\caption{Normalized margins and certified radii in the
		original coordinates. Entries are approximations rounded to nearest;
        the strict perturbation guarantee uses the unrounded
		rational quantities. Subscripts $0$ and $b$ denote the
		unbalanced and balanced boundary methods.}
	\label{tab:balancing-certificates}
\end{table}

For $P_{16,4}$, balancing reduced the bisection count from 17 to 8 and
increased the verified radius by a factor of about 157. For $P_{10,1}$,
the radius decreased. Both estimates use the infinity norm in the
original coordinates. None of the three negative controls yielded a
certificate within fifteen bisections.

\FloatBarrier
\subsection{A direction with a known critical point}
\label{subsec:known-threshold}

For an exact reference calculation in $\mathbb{R}^4$, take
\[
\Pi=\frac{\mathbf{1}\mathbf{1}^T}{4},
\qquad Q=I-\Pi,
\qquad
A(t)=-(1-t)Q,\quad 0\le t\le1.
\]
For $t<1$, zero is algebraically simple with positive right and
left eigenvectors $\mathbf{1}$; at $t=1$, the matrix is zero and
is not algebraically positive. At $t=0$, choose $p=\mathbf{1}$
and $y^{(i)}=\mathbf{1}-e_i$. The trial level is zero, and
$(A(0)^Ty^{(i)})_j=-1/4$ for $j\ne i$. Since $\|y^{(i)}\|_1=3$
and $\kappa(p)=1$, we obtain $\varepsilon_{\mathrm{cert}}=1/16$.
The same vectors remain a valid certificate for every $t<1$,
with normalized margin $(1-t)/12$. Meanwhile,
$\|A(t)-A(0)\|_\infty=\frac32t$, so the first loss of algebraic
positivity along this segment occurs at distance $3/2$, which is
$24$ times the certified radius. This comparison concerns one
direction, not the distance to the complement of the class over
all perturbations. Moreover, algebraic positivity returns for
$t>1$, where zero is again algebraically simple with positive
eigenvectors; membership in the class is therefore not monotone
along the full line.

\section{Concluding remarks}
\label{sec:conclusion}

Theorem~\ref{thm:characterization} characterizes algebraic
positivity through a condition on the right extremizers of the
cone minimax quotient alone. Sections~\ref{sec:certificates}--%
\ref{sec:quantitative} turn this condition into finite,
verifiable certificates and provide an explicit perturbation
radius.

The computational performance of this approach for large sparse
matrices remains an open question. The face tests use the entries
of the matrix directly, avoid forming matrix powers, and can be
solved independently for different faces. These features may be
useful for large sparse problems, although the present experiments
do not establish a computational advantage over polynomial or
spectral approaches. A systematic comparison should account for
sparsity, certificate margins, memory requirements, and the cost
of rigorous verification.

Another direction is the extension to eigenvalue problems for
differential and integral operators. In finite dimensions, the
Cayley--Hamilton theorem reduces algebraic positivity to a linear
feasibility problem for polynomial coefficients of degree at most
$n-1$; see Remark~\ref{rem:polynomial}. Thus the spectral condition
in assertion~\textup{(iii)} of
Theorem~\ref{thm:characterization}, including algebraic simplicity,
can also be certified through the polynomial definition.
No comparable degree bound is generally available in infinite
dimensions. For unbounded operators, polynomial expressions
additionally require careful treatment of their domains and of
the meaning of positivity.

The variational formulation suggests a different route to such
extensions. The quotient, cone levels, and boundary-exclusion
condition can be formulated using an operator and a suitable
duality pairing, without introducing operator polynomials.
However, the finite-dimensional proof of
\textup{(i)}$\Rightarrow$\textup{(iii)} relies on the kernel and
rank relation in~\eqref{eq:kernel} and on the description of the
range of $A-\lambda I$ as a hyperplane. An operator analogue
would require appropriate assumptions on attainment, cone
geometry, and spectral structure, possibly within a Fredholm
framework. The central question is whether exclusion of boundary
extremizers can again force an algebraically simple eigenvalue
with positive eigenfunctions of the operator and its adjoint,
using a notion of positivity suited to the underlying
function space.

\section*{Data availability}
The code used for the numerical experiments in
Section~\ref{sec:numerical-comparison} and the exact rational
certificates are available from the author upon reasonable
request.

\section*{Declaration of generative AI and AI-assisted technologies in the writing process}

During the preparation of this work the author used ChatGPT (OpenAI) and Claude (Anthropic) in order to improve the readability, language, and structure of the manuscript. After using these tools, the author reviewed and edited the content as needed and takes full responsibility for the content of the published article.

\end{document}